\documentclass[12pt]{article}
\usepackage{amssymb,mathtools}
\usepackage[thmmarks,amsmath]{ntheorem}
\usepackage{graphicx}
\usepackage{booktabs}
\usepackage[T1,OT1]{fontenc}
\usepackage{tikz}
\usetikzlibrary{arrows.meta,calc,positioning}
\usepackage{enumitem}
\setlist[enumerate]{itemsep=0pt,parsep=0pt,topsep=2pt}
\usepackage[hang,flushmargin]{footmisc}
\usepackage[font=footnotesize,skip=0pt,textfont=rm,labelfont=rm]{caption}
\usepackage{cite}
\usepackage{hyperref}
\hypersetup{
	colorlinks=true,linkcolor=blue,anchorcolor=blue,citecolor=blue,urlcolor=blue
}

{
	\theoremstyle{nonumberplain}
	\theoremheaderfont{\bfseries}
	\theorembodyfont{\normalfont}
	\theoremsymbol{\mbox{$\Box$}}
	\newtheorem{proof}{Proof}
}
\newtheorem{theorem}{Theorem}[section]
\newtheorem{proposition}{Proposition}[section]
\newtheorem{lemma}{Lemma}[section]
\newtheorem{corollary}{Corollary}[section]

\usepackage[a4paper,margin=2.5cm]{geometry}
\begin{document}
	
	\title{\textbf{A sharp bound on the proper bend number of VPG graphs}}
	\author{Bin Sun$^{1}$, Shou-Jun Xu$^{1}$, Yu Yang$^{2,\dagger}$\\
		{\rmfamily\small $^{1}$School of Mathematics and Statistics, Lanzhou University, Lanzhou 730000, China}\\
		{\rmfamily\small $^{2}$School of Mathematics and Statistics, Huaibei Normal University, Huaibei 235000, China}}
	\date{}
	\maketitle
	\renewcommand{\thefootnote}{\fnsymbol{footnote}}
	\footnotetext[2]{Corresponding author. E-mail address: yyang@chnu.edu.cn (Y. Yang).}
	
	\noindent\textbf{Abstract:} In a VPG representation of a graph $G$, two vertices are adjacent if and only if their grid paths intersect. The representation is proper if every intersection is an interior crossing of exactly two paths. The bend number $b(G)$ is the least $k$ for which $G$ admits a VPG representation with at most $k$ bends per path. The proper bend number $b_p(G)$ is defined analogously. The inequality $b_p(G)\leq b(G)+2$ answers a question of Chakraborty, Das, Mukherjee, and Sahoo. For every $k\geq1$, equality holds for a graph of bend number $k$, clique number three, and chromatic number four. The maximum gap $b_p(G)-b(G)$ is one for graphs of bend number zero and for triangle-free graphs of any fixed bend number. The upper bounds follow from ordering segments on each grid line, while the lower bounds use an auxiliary grid to constrain the locations of crossings.
	
	
	
	\section{Introduction}
	
	\par All graphs are finite, simple, and undirected. A {\em clique} is a set of pairwise adjacent vertices. The {\em clique number} $\omega(G)$ is the size of a largest clique in $G$, and the {\em chromatic number} $\chi(G)$ is the least number of colors in a proper vertex coloring of $G$. A graph is {\em triangle-free} if $\omega(G)\leq2$.
	
	\par The infinite square grid has vertex set $\mathbb Z^2$, with $(x_1,y_1)$ and $(x_2,y_2)$ adjacent exactly when $|x_1-x_2|+|y_1-y_2|=1$. A {\em grid path} is a simple path of positive length in this grid. A {\em segment} is a maximal horizontal or vertical portion of a path. Its {\em supporting line} is the row or column containing it. Two consecutive segments form the {\em arms} of a {\em bend} at their common endpoint. The endpoints of a path are called {\em ends} or {\em free ends}, even when shared with other paths. An end is horizontal or vertical according to the orientation of its incident segment, called the {\em end segment}.
	
	\par A {\em VPG representation} of a graph $G$ assigns a grid path $P_v$ to each vertex $v$ so that, for distinct vertices $u,v$, $uv\in E(G)$ if and only if $V(P_u)\cap V(P_v)\ne\varnothing$. A graph admitting such a representation is a {\em Vertex intersection graph of Paths on a Grid} (VPG graph). More generally, the {\em intersection graph} of an indexed family of sets has one vertex for each member, with two distinct vertices adjacent precisely when the corresponding sets intersect. Closed intervals on a line give rise to {\em interval graphs}. Asinowski et al.~\cite{asinowski2012vertex} proved that VPG graphs coincide with string graphs, the intersection graphs of curves in the plane~\cite{ehrlich1976intersection}.
	
	\par In geometric arguments, a path is identified with the union of its closed segments. An {\em interior crossing} is a point in the relative interiors of a horizontal segment of one path and a vertical segment of another. Two segments {\em overlap} if their intersection has positive length. Two paths approach a common end from opposite directions along the same line if their end segments lie on opposite rays from that end. For a family with finitely many intersection points, the {\em special points} are the ends, bends, and intersection points, counted without multiplicity.
	
	\par A path family and its corresponding representation are {\em proper} if there are finitely many intersection points, each an interior crossing of exactly two paths. Two paths may cross more than once. For an integer $k\geq0$, a {\em $B_k$-VPG representation} uses at most $k$ bends per path. Graphs admitting such a representation form the class $B_k$-VPG. The least such $k$ for $G$ is the {\em bend number} $b(G)$. Restricting to proper representations gives the class $PB_k$-VPG and the {\em proper bend number} $b_p(G)$~\cite{chakraborty2019bounds}.
	
	\par With real coordinates, VPG paths are simple rectilinear polygonal arcs of positive length, and adjacency is defined by geometric intersection. Ranking the distinct coordinates of ends and bends on each axis preserves bends, intersections, and crossing orders on the resulting integer grid. Hausdorff distances are measured before rank replacement. A {\em finite grid} is a rectangular portion of the square grid, up to translation and uniform scaling. The elementary squares are the {\em cells}, and their side length is the {\em mesh}.
	
	\par The projection of a path onto either axis is a closed interval, possibly degenerate. The {\em common projection} of a family of paths onto an axis is the intersection of their projections onto that axis. In {\em lexicographic order}, $(a,b)$ precedes $(a',b')$ if $a<a'$ or if $a=a'$ and $b<b'$.
	
	\par Distances in the plane are measured in the {\em maximum norm} $\|(x,y)\|_\infty=\max\{|x|,|y|\}$. For a point $z$ and a nonempty compact set $P\subseteq\mathbb R^2$, let $d_\infty(z,P)=\min_{p\in P}\|z-p\|_\infty$. For $\delta>0$, the {\em open $\delta$-neighborhood} of $P$ is
	\[
	N_\delta(P)=\{z\in\mathbb R^2:d_\infty(z,P)<\delta\}.
	\]
	Replacing $<$ by $\leq$ gives the closed $\delta$-neighborhood. In particular, $N_\delta(\{p\})$ is the open axis-parallel square of side length $2\delta$ centered at $p$.
	
	\par The {\em Hausdorff distance} between nonempty compact sets $P,Q\subseteq\mathbb R^2$ is
	\[
	d_H(P,Q)=\max\left\{\max_{p\in P}d_\infty(p,Q),\ \max_{q\in Q}d_\infty(q,P)\right\}.
	\]
	By compactness, $d_H(P,Q)<\delta$ if and only if $P\subseteq N_\delta(Q)$ and $Q\subseteq N_\delta(P)$. This criterion applies to grid paths since each is a finite union of closed segments.
	
	\par For an oriented closed polygonal walk $W$ and a point $z$ not on $W$, the {\em winding number} of $W$ about $z$ is the net number of turns of the vector $w-z$ as $w$ traverses $W$ once, with counterclockwise turns counted positively.
	
	\par The two bend numbers can differ even when $b(G)=0$. For instance, three intervals with a common point represent $K_3$. In any proper representation by straight segments, the horizontal and vertical segments form two independent sets, so the graph is bipartite. In fact, $PB_0$-VPG is precisely the class of {\em grid intersection graphs}, represented by horizontal and vertical segments with parallel segments pairwise disjoint~\cite{hartman1991grid}. Extending the segments slightly makes every intersection an interior crossing. As Chaplick et al.~\cite{chaplick2012bend} observed, a result of Bellantoni et al.~\cite{bellantoni1993grid} implies that every bipartite $B_0$-VPG graph is a grid intersection graph.
	
	\par For planar graphs, Chalopin et al.~\cite{chalopin2010planar} obtained representations by curves in which each pair meets at most once. Chaplick and Ueckerdt~\cite{chaplick2013planar} showed that two bends per grid path suffice for every planar graph, and Biedl and Derka~\cite{biedl2016string} obtained the same bound with at most one crossing per pair. Gon\c{c}alves et al.~\cite{goncalves2018planar} later proved that every planar graph is an intersection graph of $L$-shapes.
	
	\par For each $k\geq1$, Chaplick et al.~\cite{chaplick2012bend} constructed a graph $G$ in $PB_k$-VPG but outside $B_{k-1}$-VPG, so $b(G)=b_p(G)=k$. Chakraborty et al.~\cite{chakraborty2019bounds} asked whether $b_p(G)-b(G)$ is bounded by an absolute constant over all string graphs $G$. They also asked about a multiplicative bound of the form $b_p(G)\leq c\,b(G)$. The following theorem answers Question~2 in Section~6 of their paper.
	
	\begin{theorem}\label{thm1.1}
		For every VPG graph $G$,
		\[
		b(G)\leq b_p(G)\leq b(G)+2.
		\]
		If $b(G)=0$, then $b_p(G)\leq1$, with equality for $K_3$. For each integer $k\geq1$, some graph $G_k$ satisfies
		\[
		b(G_k)=k,\quad b_p(G_k)=k+2,\quad \omega(G_k)=3,\quad \chi(G_k)=4.
		\]
	\end{theorem}
	
	\par For graphs with $b(G)\geq1$, the theorem yields $b_p(G)\leq3b(G)$, with equality for $G_1$. Since $b(K_3)=0$ and $b_p(K_3)=1$, no multiplicative bound holds for all string graphs.
	
	\par Felsner et al.~\cite{felsner2016intersection} observed that small adjustments to ends and bends remove overlaps in their two-bend drawing for complements of full subdivisions. In general, moving one segment may destroy several intersections. The construction in Section~2 avoids this difficulty by ordering the segments on each grid line before separating them. The construction introduces new bends only at the ends of the paths.
	
	\par Two paths approaching a common end from opposite directions along a line may require an extra segment to cross nearby. A lower bound must also account for other drawings of the same graph. Section~3 places many copies of a drawing on a shared grid. In any proper representation satisfying the prescribed bend bound, some copy approximates the original drawing after a common change of coordinates. Section~4 uses this property to prove the lower bound in Theorem~\ref{thm1.1}.
	
	\par For triangle-free graphs, the argument in Section~2 gives $b_p(G)\leq b(G)+1$. The $3$-colorable examples in Section~5 attain equality at every bend number.
	
	\section{From intersections to crossings}
	
	\begin{theorem}\label{thm2.1}
		For every VPG representation $(P_v:v\in V(G))$ of a graph $G$, there is a proper VPG representation $(P'_v:v\in V(G))$ of $G$ in which each $P'_v$ has at most two more bends than $P_v$. For an input of $s$ segments in total, the construction takes $O(s\log(s+1))$ time and $O(s)$ space in the comparison model with constant-time arithmetic.
	\end{theorem}
	
	\begin{proof}
		\par Assume the family is nonempty. We extend each path at both ends along the incident segments. The extension lengths are small, positive, and pairwise distinct, even for coincident ends. The new $x$-coordinates of horizontal ends must be distinct and avoid the $x$-coordinates of all original ends and bends. The same rule applies to the $y$-coordinates of vertical ends. At each step only finitely many values are excluded.
		
		\par At each new end we add a short perpendicular segment in either direction. We call these {\em short segments} and the remaining segments, including the extensions, {\em old segments}. By construction, no short segment shares a supporting line with another segment. Sufficiently small additions preserve simplicity and nonedges, and every original end now lies in the interior of an old segment.
		
		\par Each old horizontal segment now has a vertical arm at each endpoint. Its {\em type} records the two arms from left to right, with $+$ for an upward arm and $-$ for a downward arm. On each row the order of types from bottom to top is $++$, $-+$, $+-$, $--$.
		
		\par Table~\ref{tab1} orders segments of the same type by their horizontal projections $[a,b]$ after extension and before displacement. Remaining ties may be broken arbitrarily.
		
		\begin{table}[htbp]
			\centering
			\caption{Order of old segments on a row, from bottom to top.}
			\label{tab1}
			\begin{tabular}{cl}
				\toprule
				Type & Order within the type\\
				\midrule
				$++$ & Increasing length\\
				$-+$ & Increasing lexicographic order of $(a,b)$\\
				$+-$ & Decreasing lexicographic order of $(a,b)$\\
				$--$ & Decreasing length\\
				\bottomrule
			\end{tabular}
		\end{table}
		
		\par For a vertical segment we read the arms from bottom to top, with $+$ for right and $-$ for left. The same rules, applied to the vertical projection $[a,b]$, determine the order from left to right. Before moving any segment, we number the $m$ old segments on each line consecutively from $1$ to $m$ in the prescribed order, continuing the numbering across types.
		
		\par We now sort the distinct coordinates of all ends and bends on each axis. Let $g$ be the smallest gap between consecutive values in either list. For the old segments on each line we choose distinct parallel supporting lines in the prescribed order, each at distance less than $g/10$ from the original line. For example, the $j$th segment on $y=y_0$ can be placed on $y=y_0+jg/(20m)$, and similarly for columns.
		
		\par The supporting lines of the short segments remain fixed. Each bend moves to the intersection of the lines supporting its two arms, and each free end moves along its line by less than $g/10$ to avoid perpendicular supporting lines. These displacements preserve all strict inequalities between coordinates on the same axis. Hence disjoint segments remain disjoint and the paths remain simple. The supporting lines of initially collinear segments are now less than $g/5$ apart, while every segment has length at least $4g/5$.
		
		\par Parallel segments now have distinct supporting lines. A second path through a bend would therefore have to share a supporting line with one of the arms, which is impossible. Intersections at free ends are also excluded by construction. Thus every intersection is an interior crossing of exactly two paths. It remains to verify that all adjacencies are preserved.
		
		\par Suppose two old horizontal segments overlap before displacement. Denote the lower one after displacement by $A$ and the upper one by $B$. Their projections still overlap. By the length bound, an upward arm of $A$ crosses $B$ whenever its endpoint on $A$ lies strictly inside the projection of $B$. The analogous statement holds for a downward arm of $B$.
		
		\par For distinct types, the prescribed order gives a side on which $A$ has sign $+$ and $B$ has sign $-$. Compare the endpoints on that side \emph{after} displacement, when the vertical arms lie on distinct lines. For left endpoints the one farther right lies strictly inside the other segment's projection, and for right endpoints the one farther left does. In either case the sign at that endpoint ensures a crossing.
		
		\par Suppose the types agree but the projections before displacement differ. For type $++$, $A$ was at most as long as $B$, so at least one endpoint of $A$ lay strictly inside the projection of $B$. In Fig.~\ref{fig1}(a), the shorter dashed segment $A$ lies below the solid segment $B$. Both endpoints of $A$ lie strictly inside the projection of $B$, so both upward arms cross $B$.
		
		\par For type $-+$, if the left endpoints differed, the left endpoint of $B$ lay strictly inside the projection of $A$. If they coincided, the right endpoint of $A$ lay strictly inside the projection of $B$. These inclusions persist. Reflection in the original row and interchange of $A$ and $B$ reduce the cases $--$ and $+-$ to $++$ and $-+$, respectively.
		
		\par If the projections also agree, we follow both paths from the same endpoint of the common segment. The next two segments extend in the same direction and overlap. Neither is short, since every short segment has its own supporting line. We continue from the opposite endpoints whenever the types and projections still agree. Since both paths are finite and terminate in short segments, one of the preceding cases must occur. For vertical overlaps the axes are interchanged.
		
		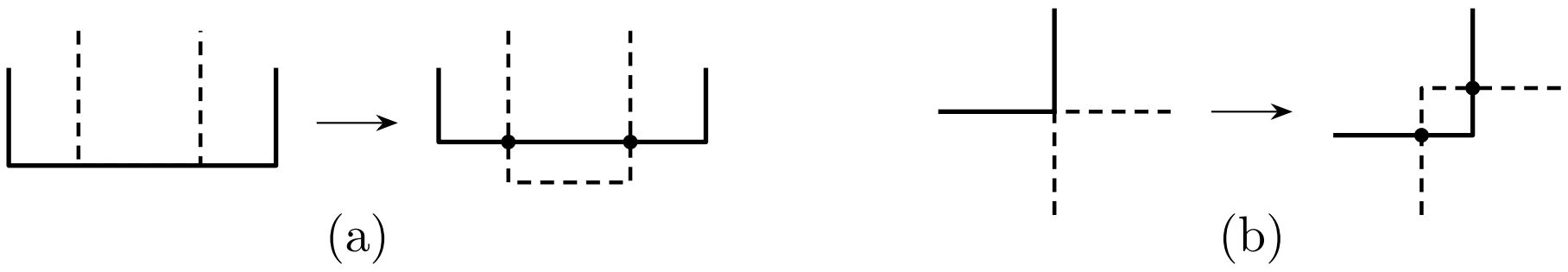
\begin{figure}
			\centering
			\begin{tikzpicture}[x=.89cm,y=.86cm,font=\small,line join=round,
				pa/.style={draw=black,line width=1pt},
				pb/.style={draw=black,densely dashed,line width=.85pt}]
				\draw[pa] (0,.87)--(0,0)--(2.3,0)--(2.3,.87);
				\draw[pb] (.6,1.2)--(.6,0)--(1.65,0)--(1.65,1.2);
				\draw[-{Stealth}] (2.65,.38)--(3.35,.38);
				\draw[pa] (3.7,.87)--(3.7,.21)--(6,.21)--(6,.87);
				\draw[pb] (4.3,1.2)--(4.3,-.15)--(5.35,-.15)--(5.35,1.2);
				\foreach \x in {4.3,5.35}{\fill (\x,.21) circle (1.6pt);}
				\node at (3,-.65) {(a)};
				\begin{scope}[shift={(8,.48)}]
					\draw[pa] (0,0)--(1,0)--(1,.92);
					\draw[pb] (1,-.92)--(1,0)--(2,0);
					\draw[-{Stealth}] (2.35,0)--(3.05,0);
					\draw[pa] (3.4,-.21)--(4.6,-.21)--(4.6,.92);
					\draw[pb] (4.16,-.92)--(4.16,.21)--(5.4,.21);
					\fill (4.16,-.21) circle (1.6pt);
					\fill (4.6,.21) circle (1.6pt);
					\node at (2.7,-1.13) {(b)};
				\end{scope}
			\end{tikzpicture}
			\caption{(a) Overlapping segments of type $++$. (b) Bends in opposite quadrants. Dots mark the new crossings.}
			\label{fig1}
		\end{figure}
		
		\par Now consider two paths that intersect in the original representation but have no overlapping old segments after extension. At each original intersection point the extended paths use disjoint pairs of grid directions. Either both pass straight through the point, in which case the crossing persists, or they bend into opposite quadrants.
		
		\par Let the horizontal arms of $P$ and $Q$ extend left and right, respectively. In Fig.~\ref{fig1}(b), the solid path $P$ turns upward and the dashed path $Q$ downward. Their horizontal arms have types in $\{++,-+\}$ and $\{-+,--\}$, respectively. The arm of $P$ is placed below that of $Q$, since the only possible tie is of type $-+$ and the arm of $P$ extends farther left. On the column, the vertical arm of $Q$ has sign $+$ at its upper endpoint and that of $P$ has sign $-$ at its lower endpoint. The same rule places the vertical arm of $Q$ to the left of that of $P$. If the types agree, the arm of $Q$ precedes that of $P$ since it extends farther downward. Each horizontal arm now crosses the other path's vertical arm.
		
		\par If $P$ turns downward and $Q$ upward, the horizontal arm of $P$ lies above that of $Q$, while the vertical arm of $Q$ again lies to the left of that of $P$. In both comparisons a tie is possible only for type $+-$, for which decreasing lexicographic order places the arm of $Q$ first. The two paths again cross twice.
		
		\par For the integer implementation, let $n>0$ denote the number of paths. We multiply the coordinate ranks by $40n$ and call the rows and columns at these coordinates the input lines. Numbering the $2n$ ends separately, even when several coincide, we extend end $i$ by $i$ units for $1\leq i\leq2n$ and give each short segment length $4n$. In the maximum norm, all additions lie within distance $4n$ of their original ends, while disjoint input segments are at least $40n$ apart. The supporting line of the short segment at end $i$ is at distance $i$ from the nearest parallel input line.
		
		\par We scale all coordinates by $20s$. In the order determined after extension, we shift the supporting line of the $j$th old segment by $j$ units, upward for rows and rightward for columns. The smallest positive coordinate gap before the shift is at least $20s$, whereas $j\leq s$. Before this second scaling, every free end was at distance $4n$ from the nearest perpendicular input line, and each supporting line was within $2n$ of a parallel input line. Thus the distance from any free end to any perpendicular supporting line was at least $2n$. After scaling, this separation exceeds the maximum displacement of $s$ units.
		
		\par Sorting the coordinates, ordering the segments on each line, and replacing the final coordinates by their ranks together require $O(s\log(s+1))$ time and $O(s)$ space. The remaining steps take linear time. The final grid has $O(s)$ rows and columns.
	\end{proof}
	
	\begin{proposition}\label{prop2.1}
		If $b(G)=0$, then $b_p(G)\leq1$. Equality holds for $K_3$.
	\end{proposition}
	\begin{proof}
		\par We extend each segment as in Theorem~\ref{thm2.1}, with distinct new endpoint coordinates on each axis. We add a short upward arm at the right endpoint of each horizontal segment. On each row we order the segments from bottom to top by increasing $x$-coordinate of the right endpoint, keeping the $x$-coordinates of both endpoints fixed. For an overlapping pair, the right endpoint of the lower segment lies strictly inside the projection of the upper segment, so the upward arm crosses it. The vertical case follows by interchanging the axes. The extensions turn all perpendicular intersections into interior crossings. Sufficiently small displacements preserve these crossings and all nonedges. Equality holds for $K_3$ since it has an interval representation and is not bipartite.
	\end{proof}
	
	\begin{theorem}\label{thm2.2}
		Let $(P_v:v\in V(G))$ be a VPG representation of $G$ in which each point belongs to at most two paths. Then $G$ has a proper representation $(P'_v:v\in V(G))$ in which each $P'_v$ has at most one more bend than $P_v$. In particular, $b_p(G)\leq b(G)+1$ for every triangle-free VPG graph $G$.
	\end{theorem}
	\begin{proof}
		\par We first extend both ends of every path as in Theorem~\ref{thm2.1}, without yet adding short segments. For sufficiently small extensions no point lies on three paths. Otherwise, some fixed triple of paths would have a common point for arbitrarily small extensions. By compactness, a subsequence of such points would converge to a point on all three original paths.
		
		\par Consider the edges for which the paths have no interior crossing and neither contains a bend of the other. All intersections for these edges are between parallel segments, since no free end lies on a perpendicular segment and perpendicular segments meeting in their interiors cross. For each such edge we choose two intersecting parallel segments. Their intersection is an interval bounded by free ends, as neither path bends there. The interval has positive length since no two free ends coincide.
		
		\par Each such edge can be assigned to a distinct path having a free end at an endpoint of the chosen interval. Indeed, no free end belongs to two of these intervals, since three paths would meet there. Thus any $d$ intervals have $2d$ distinct endpoints belonging to at least $d$ paths. Hall's theorem~\cite{hall1935representatives} gives the assignment even if both endpoints of an interval belong to the same path.
		
		\par For each edge so assigned, we add a short perpendicular segment at an endpoint of the interval that is a free end of the assigned path. The extension coordinates ensure that the new supporting lines avoid all other free ends. Sufficiently short additions preserve simplicity, nonedges, and the condition on triples. We choose the new free ends off all perpendicular supporting lines. Each path gains at most one bend. For every edge we can now select either an interior crossing or a bend of one path on the other. At such a bend the other path either passes straight through or also bends.
		
		\par These choices determine comparisons among segments on the same line. An interior crossing imposes no constraint. If a bend of $P$ lies in the interior of a horizontal segment of $Q$, we place that segment above the horizontal arm of $P$ when the vertical arm of $P$ points upward, and below it otherwise. For a vertical segment of $Q$ the roles of the axes are interchanged.
		
		\par If both paths bend at the chosen point, we arrange for the horizontal arm of $P$ to cross the vertical arm of $Q$. The vertical arm of $Q$ must lie to the right of the vertical arm of $P$ if the horizontal arm of $P$ points right, and to its left otherwise. Similarly, the horizontal arm of $P$ must lie above the horizontal arm of $Q$ if the vertical arm of $Q$ points up, and below it otherwise.
		
		\par On each grid line the intersection graph of the closed segments is a forest. Indeed, on a cycle choose a segment that ends first, reading a row from left to right or a column from bottom to top. Both neighbors on the cycle contain this endpoint. Since parallel segments of a simple path are disjoint, three distinct paths would contain the same point, a contradiction.
		
		\par Each comparison orients an edge of this forest. Since only one intersection was selected for each pair of intersecting paths, no edge receives conflicting orientations. The comparisons therefore extend to a linear order on each line. Using the displacement bounds of Theorem~\ref{thm2.1}, we separate the segments in these orders, keeping the $x$-coordinates of horizontal free ends and the $y$-coordinates of vertical free ends fixed. At each selected bend, the prescribed orders and small displacements place the crossing in the relative interiors of both segments. Existing crossings persist, free ends avoid perpendicular supporting lines, and no new adjacencies arise.
		
		\par In a representation of a triangle-free graph, no point can belong to three paths. Applying the construction to a representation with at most $b(G)$ bends per path gives the stated bound.
	\end{proof}
	
	\par Splitting one side of a rectangle at its midpoint gives $b(C_5)=0$. Since $C_5$ is not bipartite, Theorem~\ref{thm2.2} gives $b_p(C_5)=1$.
	
	\section{Forcing a copy close to a given drawing}
	
	\par The grid construction in the Noodle-Forcing Lemma of Chaplick et al.~\cite{chaplick2012bend} builds on work of Kratochv\'il and Matou\v{s}ek~\cite{kratochvil1994intersection}. Chmel and Jel\'inek~\cite{chmel2023string} used that lemma to prescribe the number of crossings for each pair of adjacent vertices. The following variant controls the order of crossings and allows paths to meet at a common end.
	
	\begin{lemma}\label{lem3.1}
		Let $\mathcal S$ be a finite family of grid paths with no point common to three paths. Suppose that for each intersecting pair, either all intersections are interior crossings or the paths meet only at a common end approached from opposite directions along the same line. There exists a proper family $\mathcal A$ of horizontal and vertical segments meeting the paths of $\mathcal S$ only in interior crossings such that the intersection graph $H$ of $\mathcal S\cup\mathcal A$ has the following properties.
		\begin{enumerate}[label=(\roman*)]
			\item In every proper VPG representation of $H$, there is an injective map from the intersection points of $\mathcal S$ to crossings of the corresponding pairs of paths. The map preserves the order along each path, with reversals allowed independently.
			\item No triangle of $H$ contains a vertex corresponding to a segment of $\mathcal A$.
		\end{enumerate}
	\end{lemma}
	\begin{proof}
		\par We enclose the paths in a finite grid with at least four rows and four columns of cells and two empty layers along the boundary. By finiteness and compactness, we can choose the mesh $\eta$ so small that no cell meets two disjoint segments and any two distinct special points are more than $3\eta$ apart. A small translation keeps special points off grid lines and grid vertices off the paths.
		
		\par Index cells by row and column. If cells $(r,c)$ and $(r',c')$ contain distinct special points, then $\max\{|r-r'|,|c-c'|\}\geq3$. Every cell meeting two paths contains an intersection of the paths. For perpendicular segments both coordinates of the crossing lie within the bounds of the cell. For collinear segments the common end lies between their portions in the cell. Each grid edge meets at most one segment. Two segments meeting the same grid edge would be perpendicular to it and would have to intersect, placing their common end on the grid. No path returns to a cell, since consecutive segments share only the cell containing their bend and nonconsecutive segments meet disjoint sets of cells.
		
		\par Near each grid vertex we place a {\em vertex pair} of short crossing segments, one horizontal and one vertical. Along each grid edge $e$ we draw a segment $L_e$ that ends before reaching either vertex pair. Near each endpoint of $L_e$, a perpendicular {\em joining segment} crosses both $L_e$ and the member of the nearby pair parallel to $L_e$, as in Fig.~4 of Chaplick et al.~\cite{chaplick2012bend}. Of the new segments, only the $L_e$ intersect the original paths, at the same points as the corresponding grid edges.
		
		\begin{figure}
			\centering
			\begin{tikzpicture}[x=.755cm,y=.82cm,font=\small,line join=round]
				\foreach \a in {0,4.7}{
					\draw[thin,dotted] (\a,-1.23)--(\a,1.32);
					\draw[thick] (\a-.83,.21)--(\a+.83,.21) (\a+.19,-.93)--(\a+.19,.93);
					\draw[thick] (\a-.55,-.11)--(\a-.55,.34) (\a+.55,-.11)--(\a+.55,.34);
					\draw[thick] (\a-.1,-.62)--(\a+.3,-.62) (\a-.1,.62)--(\a+.3,.62);
					\draw[thick] (\a,-1.35)--(\a,-.5) (\a,.5)--(\a,1.35);
				}
				\draw[thick] (-1.25,0)--(-.44,0) (.44,0)--(4.26,0) (5.14,0)--(5.95,0);
				\draw[very thick,dashed] (2.35,-1.28)--(2.35,1.31);
				\node at (1.47,.36) {$L_e$};
				\node at (2.35,-1.87) {(a)};
				\begin{scope}[shift={(7.08,-1.2)}]
					\foreach \x in {0,...,5}{\draw[thin] (\x,0)--(\x,2.4);}
					\foreach \y in {0,.8,1.6,2.4}{\draw[thin] (0,\y)--(5,\y);}
					\draw[very thick,dashed] (.35,1.13)--(2.43,1.13);
					\draw[very thick] (2.43,1.13)--(4.67,1.13);
					\fill (2.43,1.13) circle (2pt);
					\node at (2.5,1.98) {$f$};
					\draw[-{Stealth}] (2.5,1.76)--(2.5,1.38);
					\node at (2.5,-.67) {(b)};
				\end{scope}
				\begin{scope}[shift={(14.15,-1.2)}]
					\draw[thin] (0,0) rectangle (3.35,2.4);
					\draw[thin] (-.65,.41)--(.6,.41)--(.6,.86)--(-.41,.86)--(-.41,1.76)--(0,1.76);
					\draw[very thick] (0,1.76)--(2.27,1.76)--(2.27,1.19)--(3.35,1.19);
					\draw[thin] (3.35,1.19)--(4,1.19);
					\draw[very thick,densely dashed] (1.13,0)--(1.13,.97)--(1.65,.97)--(1.65,2.4);
					\fill (1.65,1.76) circle (1.7pt);
					\fill (0,1.76) circle (1.6pt) (3.35,1.19) circle (1.6pt);
					\node[left] at (0,2.23) {$\widehat e_i$};
					\node[right] at (3.35,2.23) {$\widehat e_{i+1}$};
					\node at (1.675,-.67) {(c)};
				\end{scope}
			\end{tikzpicture}
			\caption{(a) A path crosses $L_e$. (b) The common end lies in cell $f$. (c) On the second visit to the recovered face, the thick arc joins $\widehat e_i$ to $\widehat e_{i+1}$ and must meet the dashed arc.}
			\label{fig2}
		\end{figure}
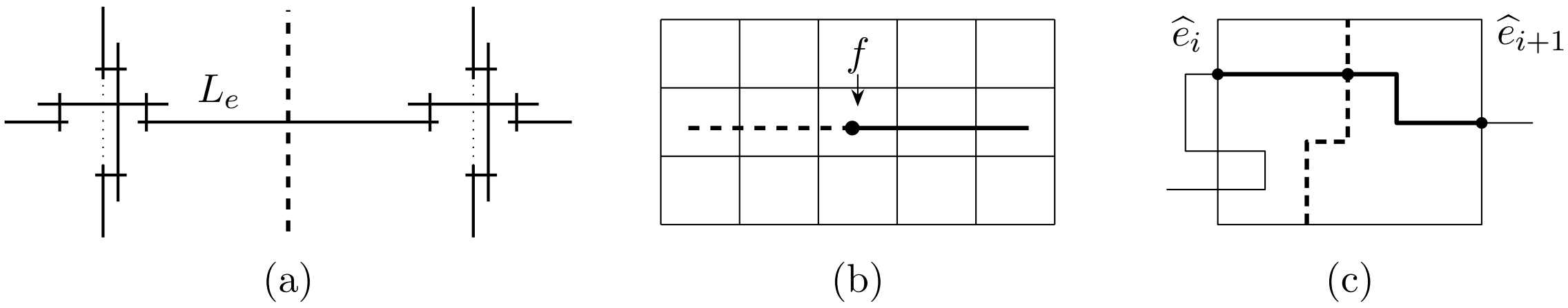
		
		\par For example, in local coordinates centered at the vertex, the two short segments lie on $x=d$ and $y=d$, each ranging from $-4d$ to $4d$ in the other coordinate. Each incident edge segment ends at distance $2d$ from the vertex. For each incident edge the joining segment lies on the corresponding line $x=\pm3d$ or $y=\pm3d$, ranging from $-d/2$ to $3d/2$ in the other coordinate. For sufficiently small $d>0$ this gives exactly the required crossings (Fig.~\ref{fig2}(a)). The resulting family $\mathcal A$ is proper and its intersection graph is bipartite. The segments $L_e$ are pairwise disjoint and each meets at most one original path. Hence no triangle of $H$ contains a vertex corresponding to a new segment, proving (ii).
		
		\par To prove (i), fix a proper representation of $H$ and write $P'$ for the path corresponding to $P\in\mathcal S\cup\mathcal A$. We first recover a drawing of the grid on the sphere. For each edge $e$, the union of $L'_e$ and the two corresponding joining paths contains a simple arc $\widehat e$ connecting the two vertex pairs. We choose the arc to meet the pairs only at its endpoints. It must contain a portion of $L'_e$, since the joining paths are disjoint and each meets only its own vertex pair. The arcs for distinct edges are disjoint, including at their endpoints. Within each vertex pair we subdivide the two paths at crossings and attachment points. A spanning tree of their union then connects the endpoints of the incident arcs.
		
		\par Contracting these disjoint trees gives a crossing-free drawing of the grid, leaving all $L'_e$ and all $P'$ with $P\in\mathcal S$ unchanged. Each elementary square bounds a face. Its vertices induce a cycle whose deletion leaves a connected graph, since every remaining vertex lies on an intact row or column. The rest of the grid therefore lies on one side of the cycle. The same argument applies to the boundary cycle, whose deletion leaves the connected inner grid. By Euler's formula these cycles account for all the faces. Denote the face corresponding to a cell $f$ by $\widehat f$.
		
		\par The path $L'_e$ contains part of $\widehat e$ and is disjoint from all other grid edges and all grid vertices. It therefore lies in the union of the two incident faces and the interior of $\widehat e$. For $P\in\mathcal S$, a crossing of $P'$ with $L'_e$ need not lie on $\widehat e$. However, every intersection of $P'$ with $\widehat e$ lies on $L'_e$, since $P'$ avoids the vertex trees and joining paths. Hence $P'$ can meet $\widehat e$ only if $P$ crosses $e$.
		
		\par Let $f_0,\ldots,f_\ell$ be the cells visited by $P$ in order, with $e_i$ separating $f_{i-1}$ and $f_i$. Since the ends of $P$ are distinct special points, $\ell\geq3$. Choose a crossing of $P'$ with each of $L'_{e_1}$ and $L'_{e_\ell}$. The first lies in $\widehat f_0$, in $\widehat f_1$, or on $\widehat e_1$, and the second lies in one of the last two faces or on their common edge. Since $P'$ can cross only $\widehat e_1,\ldots,\widehat e_\ell$, each separating consecutive faces, it remains in the listed faces and the interiors of these edges.
		
		\par If $P$ and $Q$ share an end in cell $f$, we choose any crossing of $P'$ and $Q'$. This crossing cannot lie on the recovered grid, as it would then lie on some $L'_e$ as well, contrary to properness. The two lists of cells have only $f$ in common, so the crossing lies in $\widehat f$ (Fig.~\ref{fig2}(b)).
		
		\par We traverse $P'$ from the selected crossing on $L'_{e_1}$ to the one on $L'_{e_\ell}$. At either end shared by $P$ and another path, we use the crossing chosen for that common end instead. Each transition between faces changes the index by one, even if a face is revisited. If $f_i$ contains an original interior crossing, then $2\leq i\leq\ell-2$ by the separation of special points. The subarc must reach $\widehat e_{i+1}$ and must visit $\widehat e_i$ first. We stop on first reaching $\widehat e_{i+1}$ and retain the portion starting at the last preceding visit to $\widehat e_i$. Its interior lies in $\widehat f_i$ (Fig.~\ref{fig2}(c)). The portions occur in order, since reaching a later crossing face requires passing $\widehat e_{i+1}$.
		
		\par In each face corresponding to an interior crossing, the two portions join opposite sides of the face. Their endpoints alternate along the boundary, so the portions must intersect. Selecting one crossing in each such face and retaining those chosen for common ends gives distinct crossings in the required order along every path. Since the contractions left these paths unchanged, the same choices apply in the given representation.
	\end{proof}
	
	\par To control positions as well as crossing orders, the next construction places many copies of a drawing on a shared grid. The bend bound ensures that the relevant portions of the grid paths are straight in at least one copy.
	
	\begin{lemma}\label{lem3.2}
		Let $\mathcal P=(P_v:v\in V)$ be a nonempty finite family of grid paths, $t\geq0$ an integer, and $\delta>0$. There is a graph $F$ represented by $N\geq1$ translated copies of $\mathcal P$ together with a proper family of horizontal and vertical segments. Paths in different copies are disjoint. Label the vertex corresponding to $P_v$ in copy $i$ by $(i,v)$. In any proper $B_t$-VPG representation of $F$, let $Q_{i,v}$ denote the path representing $(i,v)$. Then there exist an index $i\in\{1,\ldots,N\}$ and a coordinate transformation $\Phi$ of the entire drawing such that
		\begin{equation}\label{eq1}
			d_H\bigl(\Phi(Q_{i,v}),P_v\bigr)<\delta\qquad\text{for all }v\in V.
		\end{equation}
		The transformation $\Phi$ consists of a permutation and possible reversals of the coordinate axes followed by a map $(x,y)\mapsto(f_x(x),f_y(y))$, where $f_x$ and $f_y$ are strictly increasing piecewise linear bijections of $\mathbb R$.
	\end{lemma}
	
	\begin{proof}
		\par We call the paths in the copies of $\mathcal P$ the {\em main paths}. Two kinds of {\em auxiliary segments} enforce~\eqref{eq1}. In the selected copy $i$, polygon sides confine $P'_v=\Phi(Q_{i,v})$ to a neighborhood of $P_v$, while short segments crossing $P_v$ force $P'_v$ to approach every part of $P_v$.
		
		\par For each $v$, we construct a closed region $D_v$ bounded by a simple rectilinear polygon such that
		\[
		P_v\subseteq\operatorname{int}(D_v)\subseteq D_v\subseteq N_{\delta/2}(P_v).
		\]
		In the maximum norm the closed $\rho$-neighborhood of a segment is a rectangle. We choose $0<\rho<\delta/4$ less than one quarter of the shortest segment length and sufficiently small that rectangles corresponding to nonconsecutive segments of $P_v$ are disjoint. Consecutive rectangles meet in a square centered at the bend. Forming the union in path order thus adds a strip along one boundary interval at each step, preserving the simplicity of the boundary.
		
		\par We perturb the supporting lines so that no two sides, even of different polygons, are collinear. Consecutive lines determine the new corners. Sufficiently small perturbations preserve simplicity and the inclusions above. On each $P_v$ we choose finitely many sample points $z$ in segment interiors so that every point of $P_v$ is within $\delta/4$ of a sample point. At each $z$ we draw a short perpendicular segment $M_z$, called a {\em mark}, crossing $P_v$ at $z$ and contained in $\operatorname{int}(D_v)\cap N_{\delta/4}(\{z\})$. The sample points can be chosen so that no mark shares a supporting line with another mark or a polygon side.
		
		\par We extend each side of $D_v$ slightly beyond both corners so that consecutive sides cross. By compactness the extensions can be kept in $N_\delta(P_v)$ and disjoint from $P_v$ and its marks. We choose all endpoints off perpendicular supporting lines, excluding only finitely many coordinates at each step. The extended sides and marks form a proper family $\mathcal S$ (Fig.~\ref{fig3}). The main paths will be reintroduced after the auxiliary construction.
		
		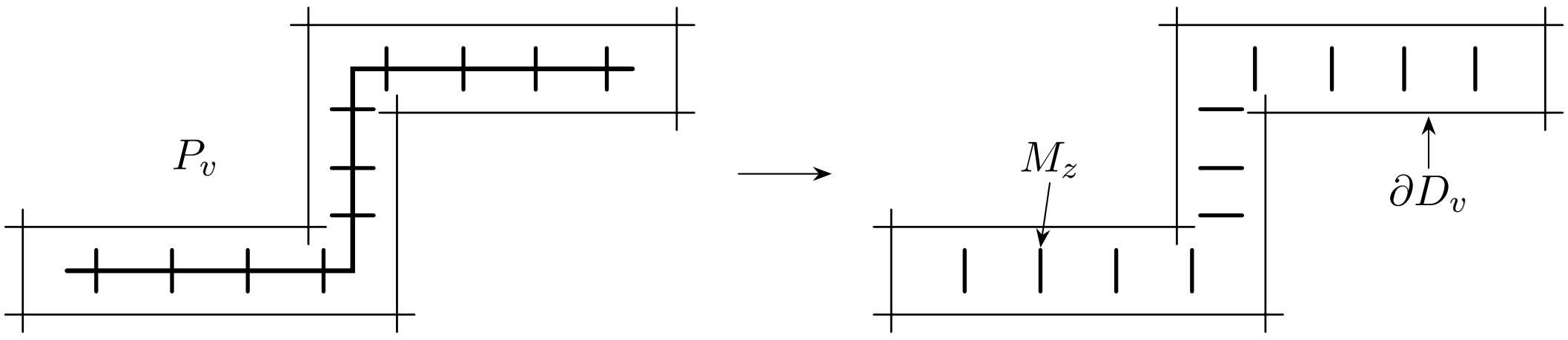
\begin{figure}
			\centering
			\begin{tikzpicture}[x=1.04cm,y=1.03cm,font=\small,line cap=round]
				\foreach \a in {0,7.45}{
					\begin{scope}[shift={(\a,0)}]
						\draw[line width=.52pt] (-.38,-.53)--(-.38,.53)
						(-.53,-.38)--(2.98,-.38) (2.83,-.53)--(2.83,1.52)
						(2.68,1.37)--(5.38,1.37) (5.23,1.22)--(5.23,2.28)
						(5.38,2.13)--(1.92,2.13) (2.07,2.28)--(2.07,.23)
						(2.22,.38)--(-.53,.38);
						\foreach \x in {.25,.9,1.55,2.2}{\draw[line width=1pt] (\x,-.18)--(\x,.18);}
						\foreach \x in {2.74,3.4,4.02,4.63}{\draw[line width=1pt] (\x,1.57)--(\x,1.93);}
						\foreach \y in {.48,.89,1.4}{\draw[line width=1pt] (2.27,\y)--(2.63,\y);}
					\end{scope}
				}
				\draw[line width=1.2pt] (0,0)--(2.45,0)--(2.45,1.75)--(4.85,1.75);
				\node at (1.1,.98) {$P_v$};
				\draw[-{Stealth}] (5.76,.84)--(6.56,.84);
				\node at (8.43,.96) {$M_z$};
				\draw[-{Stealth}] (8.43,.76)--(8.35,.2);
				\node at (11.68,.67) {$\partial D_v$};
				\draw[-{Stealth}] (11.68,.89)--(11.68,1.34);
			\end{tikzpicture}
			\caption{The thick path on the left is $P_v$. On the right only the extended sides and the short marks remain. Several marks are omitted.}
			\label{fig3}
		\end{figure}
		
		\par We enclose $\mathcal S$ in a square and superimpose a grid of mesh $h$ less than one tenth of the shortest segment length in $\mathcal S$. For each $v$, the closed $h$-neighborhoods of the extended sides of $D_v$ must lie in $N_\delta(P_v)$. The closed $h$-neighborhood of each mark $M_z$ of $P_v$ must be disjoint from these neighborhoods and lie in $\operatorname{int}(D_v)\cap N_{\delta/2}(\{z\})$. These conditions hold for sufficiently small $h$ since only finitely many positive distances are involved. We position the grid so that its lines avoid all endpoints and crossings of $\mathcal S$, leaving at least two grid lines beyond the drawing on each side.
		
		\par This square, called a {\em block}, contains $a$ horizontal and $b$ vertical grid lines. For an integer $m>t(a+b)$, we arrange $N=m^2$ translates of this block, numbered $1,\ldots,N$, in an $m\times m$ array with gaps between blocks. Joining corresponding horizontal lines across each row and vertical lines down each column gives $m(a+b)$ long segments. Extended past their outermost crossings, these segments form a proper family together with the copies of $\mathcal S$.
		
		\par We obtain $H$ by applying Lemma~\ref{lem3.1} to this family on a separate grid of mesh $\eta$ spanning the entire array. We retain all auxiliary segments and restore the main paths in each block. The auxiliary vertices induce $H$ in the resulting graph $F$.
		
		\par Fix a proper $B_t$-VPG representation of $F$ and choose the crossings guaranteed by Lemma~\ref{lem3.1} in its restriction to $H$. Consider a long segment and a block it traverses. On the corresponding path we select the portion between its first and last chosen crossings with paths representing perpendicular long segments in that block. On a given path these subpaths are disjoint for different blocks, since the chosen crossings retain their order up to reversal. Each bend thus belongs to a subpath for at most one block. The $m(a+b)$ paths representing long segments have at most $t$ bends each. Since $tm(a+b)<m^2$, we can fix a block $i$ for which all selected subpaths are straight (Fig.~\ref{fig4}(a)).
		
		\par In this block we group the selected subpaths by the orientation of the original long segments. Subpaths from different groups cross and are perpendicular. Within each group the subpaths are therefore parallel, with their order determined by the chosen crossings along any subpath of the other group. After interchanging or reflecting the axes as needed, we map the rows and columns to their original coordinates in the reference square. We interpolate linearly between consecutive coordinates and extend by translations on the unbounded intervals. The resulting map $\Phi$ acts on the entire drawing and preserves all bends and crossings.
		
		\par For an extended side or mark $S$ in the reference square, let $S'$ be the image under $\Phi$ of the corresponding path in block $i$. In the grid of mesh $h$, the nearest lines strictly to the left, right, above, and below $S$ bound an open rectangle $R_S$. Since $S$ is longer than $10h$, a grid line crosses $S$ inside $R_S$. Along this line the chosen crossing with $S'$ lies between those with two opposite sides of $R_S$. Thus $S'$ meets $R_S$. Since $S$ avoids the four bounding lines, $S'$ avoids the paths whose straight subpaths cover the boundary of $R_S$. By connectedness, $S'\subseteq R_S$ (Fig.~\ref{fig4}(b)). Every point of $R_S$ is within $h$ of $S$.
		
		\begin{figure}
			\centering
			\begin{tikzpicture}[x=.95cm,y=.94cm,font=\small]
				\foreach \a in {0,1,2,3}{
					\foreach \b in {0,1,2,3}{
						\draw[thin,densely dotted] (1.36*\a,.93*\b) rectangle ++(1.08,.74);
					}
					\foreach \d in {.22,.52}{\draw[line width=.4pt] (-.22,.93*\a+\d)--(5.37,.93*\a+\d);}
					\foreach \d in {.33,.75}{\draw[line width=.4pt] (1.36*\a+\d,-.18)--(1.36*\a+\d,3.71);}
				}
				\draw[line width=1.2pt] (2.72,.93) rectangle ++(1.08,.74);
				\node at (2.59,-.65) {(a)};
				\begin{scope}[shift={(7.6,.35)}]
					\foreach \x in {0,...,6}{\draw[thin,dotted] (\x,-.35)--(\x,3.18);}
					\foreach \y in {0,.95,1.9,2.85}{\draw[thin,dotted](-.25,\y)--(6.25,\y);}
					\draw[line width=.9pt] (1,.95) rectangle (5,1.9);
					\draw (3,-.3)--(3,3.16);
					\draw[very thick] (1.27,1.2)--(2.17,1.2)--(2.17,1.55)--(4.63,1.55);
					\foreach \y in {.95,1.55,1.9}{\fill (3,\y) circle (1.8pt);}
					\node at (3.51,1.26) {$S'$};
					\node at (4.5,2.3) {$R_S$};
					\node at (3,-1) {(b)};
				\end{scope}
			\end{tikzpicture}
			\caption{(a) Several blocks share each long segment. (b) The three chosen crossings on the middle column place a point of $S'$ inside $R_S$. The four boundary paths keep $S'$ inside.}
			\label{fig4}
		\end{figure}
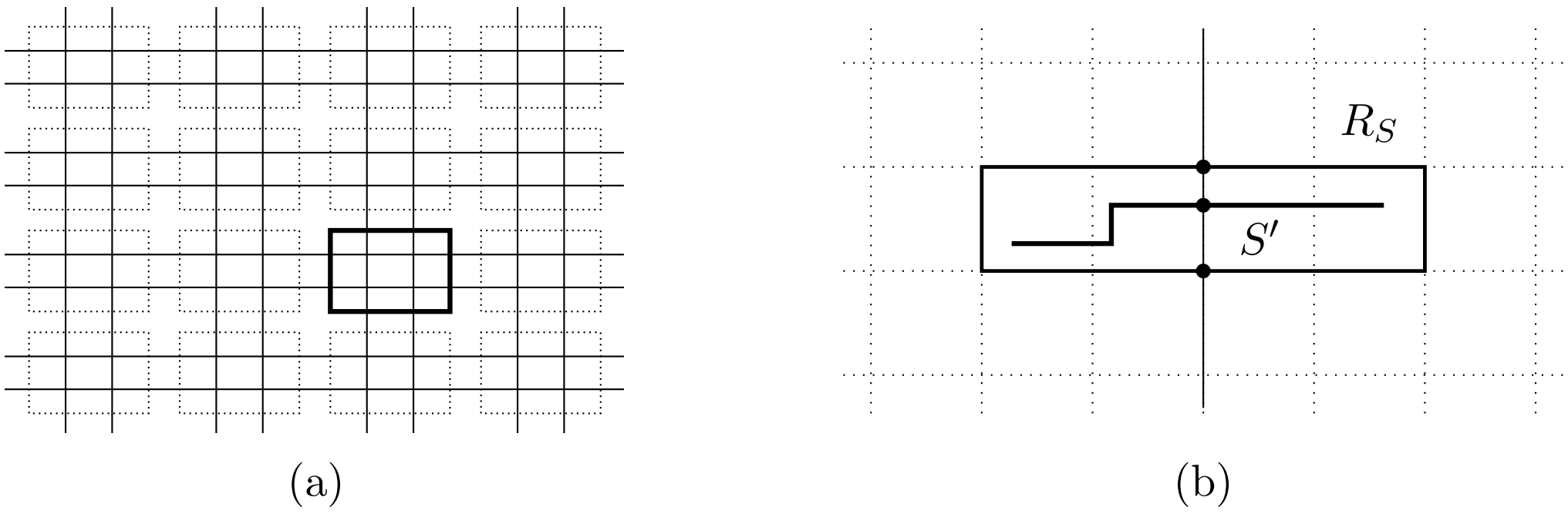
		
		\par On the path corresponding to each extended side of $D_v$, we take the subpath between its chosen crossings with the paths for the two neighboring sides. Following these subpaths in the counterclockwise order of the original sides gives a closed walk $W_v$. Since $W_v$ may cross itself, we use its winding number to locate $P'_v$.
		
		\par We parametrize each original polygon side and the corresponding subpath of $W_v$ on the same interval, matching their endpoints. Straight-line interpolation deforms $W_v$ continuously into $\partial D_v$, since the interpolations agree at shared endpoints. For each extended side $S$, both the original side and the subpath lie in the convex rectangle $R_S$, so the interpolation stays there. By the choice of $h$, the deformation stays in $N_\delta(P_v)$ and avoids every rectangle $R_{M_z}$ associated with a mark of $P_v$.
		
		\par The winding number of a closed walk about a point is invariant under deformations that avoid the point. It is also constant as the point moves along a path disjoint from the walk~\cite[Section~2.7.10]{tomdieck2008algebraic}. The rectangles $R_{M_z}$ lie in the interior of $D_v$, and $D_v\subseteq N_\delta(P_v)$. By the first property, $W_v$ has winding number one throughout these rectangles and zero outside $N_\delta(P_v)$. The path $P'_v$ intersects the transformed path for each mark of $P_v$ and is disjoint from those for the extended sides of $D_v$. Hence $P'_v$ meets a rectangle $R_{M_z}$ and avoids $W_v$. By the second property, the winding number of $W_v$ is one at every point of $P'_v$, proving $P'_v\subseteq N_\delta(P_v)$.
		
		\par Conversely, every point of $P_v$ is within $\delta/4$ of a sample point $z$. The path $P'_v$ intersects the transformed path for $M_z$ within $\delta/2$ of $z$. By the triangle inequality, every point of $P_v$ is within $3\delta/4$ of $P'_v$, which proves~\eqref{eq1}.
	\end{proof}
	
	\begin{corollary}\label{cor3.1}
		For integers $k,t\geq0$, $B_k$-VPG $\subseteq PB_t$-VPG if and only if, for every $B_k$-VPG representation $(P_v:v\in V(G))$ of a graph $G$ and every $\delta>0$, there is a proper $B_t$-VPG representation $(P'_v:v\in V(G))$ of $G$ with real coordinates such that $d_H(P'_v,P_v)<\delta$ for all $v\in V(G)$.
	\end{corollary}
	\begin{proof}
		\par Suppose the inclusion holds. The empty family requires no argument. For a nonempty $B_k$-VPG representation and $\delta>0$, Lemma~\ref{lem3.2} gives a graph $F$ in $B_k$-VPG, since all auxiliary segments are straight. Hence $F$ admits a proper $B_t$-VPG representation, and the paths $\Phi(Q_{i,v})$ in~\eqref{eq1} give the desired approximation. Conversely, replacing the coordinates of any such approximation by their ranks gives a proper $B_t$-VPG representation on the integer grid.
	\end{proof}
	
	\section{Sharpness of the bound}
	
	\par A path with $k$ bends has $k+1$ segments. If approximating each of these requires a distinct segment of a nearby path, then a bound of $k+1$ bends leaves at most one additional segment to create crossings near the two ends.
	
	\par Fix an integer $k\geq1$ and a nonempty finite family $\mathcal P=(P_v:v\in V)$ of grid paths with exactly $k$ bends each. Assume that every path satisfies the following conditions.
	\begin{enumerate}[label=(\roman*)]
		\item Parallel segments of the path have distinct supporting lines.
		\item At each end $p$, no segment of the path perpendicular to the end segment has a supporting line through $p$.
		\item If both end segments are horizontal, the ends have different $x$-coordinates. If both are vertical, the ends have different $y$-coordinates.
	\end{enumerate}
	\par Let $\mathcal E$ be a set of unordered pairs $PQ$ of paths in $\mathcal P$. For each $PQ\in\mathcal E$, the paths meet only at a common end, which they approach from opposite directions along the same line. An {\em endpoint assignment} selects, for each $P\in\mathcal P$, a subset $X_P$ of the two ends of $P$ with $|X_P|\leq1$. The assignment is {\em feasible} if $p\in X_P\cup X_Q$ for every $PQ\in\mathcal E$ with common end $p$. A selected end may cover several pairs.
	
	\begin{lemma}\label{lem4.1}
		There exists $\delta>0$ such that $(\mathcal P,\mathcal E)$ admits a feasible endpoint assignment whenever the intersection graph of $\mathcal P$ has a proper $B_{k+1}$-VPG representation $(P'_v:v\in V)$ with real coordinates satisfying $d_H(P'_v,P_v)<\delta$ for all $v\in V$.
	\end{lemma}
	\begin{proof}
		\par At each distinct end $p$ we center a small closed axis-parallel square. For each path ending at $p$, we require the square to avoid the supporting lines of all segments of that path perpendicular to its end segment at $p$. This is possible by (ii). By (iii), the squares at the two ends of a path with horizontal end segments can have disjoint $x$-projections. For vertical end segments we require disjoint $y$-projections.
		
		\par For each $P_uP_v\in\mathcal E$ with common end $p$, the intersection $N_\delta(P_u)\cap N_\delta(P_v)$ lies in the interior of the square at $p$ for all sufficiently small $\delta$. Otherwise, a sequence of points outside the interior of the square would approach both paths. By compactness, a subsequence would converge to a common point distinct from $p$.
		
		\par After choosing $k+3$ distinct interior points on each segment, we take $\delta$ sufficiently small for the preceding inclusion to hold for every pair in $\mathcal E$. We also require the chosen points on each segment to be more than $2\delta$ apart, and likewise for the parallel supporting lines of each path. Each square must be at distance greater than $\delta$ from the supporting lines excluded by (ii) at its center. These finitely many conditions can be satisfied simultaneously.
		
		\par Consider a horizontal segment of $P_v$. Since $P_v\subseteq N_\delta(P'_v)$, the path $P'_v$ meets the $\delta$-neighborhoods of all $k+3$ points chosen on this segment. A vertical segment can meet at most one such neighborhood. As $P'_v$ has at most $k+2$ segments, at least one of these neighborhoods meets a horizontal segment of $P'_v$. Its supporting line is within $\delta$ of the original line. We match one such segment to the original and proceed analogously for vertical segments. The separation of parallel supporting lines ensures that the $k+1$ matched segments of $P'_v$ are distinct, leaving at most one unmatched segment.
		
		\par At an end $p$ of $P_v$, the choice of $\delta$ ensures that no matched segment perpendicular to the end segment enters the square at $p$. We include $p$ in $X_{P_v}$ precisely when an unmatched segment of $P'_v$ is perpendicular to the end segment and meets this square. This rule selects at most one end. If the end segments are perpendicular, no segment is perpendicular to both. If they are parallel, the disjoint projections of the squares prevent the unmatched perpendicular segment from meeting both squares.
		
		\par For each $P_uP_v\in\mathcal E$ with common end $p$, the paths $P'_u$ and $P'_v$ must cross. Every such crossing lies in $N_\delta(P_u)\cap N_\delta(P_v)$ and hence in the square at $p$. One of the two crossing segments is perpendicular to the original end segments and must therefore be unmatched. It follows that $p\in X_{P_u}\cup X_{P_v}$, so the assignment is feasible.
	\end{proof}
	
	\begin{lemma}\label{lem4.2}
		Let $(\mathcal P,\mathcal E)$ satisfy the assumptions preceding Lemma~\ref{lem4.1} and admit no feasible endpoint assignment. Suppose further that the following conditions hold.
		\begin{enumerate}[label=(\roman*)]
			\item The intersection graph of $\mathcal P$ has clique number three. For every intersecting pair of paths, the common projection onto at least one axis consists of exactly one point. For each triangle, the common projection of all three paths onto each axis consists of exactly one point.
			\item The intersection graph has a $3$-coloring such that, except at finitely many heights, each horizontal line meets paths of at most two colors.
		\end{enumerate}
		Then there is a graph $G$ with
		\[
		b(G)=k,\qquad b_p(G)=k+2,\qquad \omega(G)=3,\qquad \chi(G)=4.
		\]
	\end{lemma}
	\begin{proof}
		\par With $\delta$ from Lemma~\ref{lem4.1}, we apply Lemma~\ref{lem3.2} with $t=k+1$. In the reference block, we forbid every column $x=c$ for which $\{c\}$ is a common $x$-projection in (i). We define forbidden rows analogously and include the exceptional rows in (ii). An auxiliary segment may cross a forbidden line but may not lie along it. Thus only finitely many coordinates need to be avoided when placing polygon sides, marks, and grid lines. Since $k\geq1$, both projections of each main path have positive length. We choose the mesh $h$ smaller than the minimum of these lengths.
		
		\par Blocks in the same row have identical $y$-projections, and blocks in different rows have disjoint $y$-projections. The analogous statement holds for columns and $x$-projections. Hence neither the copied segments nor the long segments lie on forbidden lines in any block. Before restoring the main paths, we translate the segments added by Lemma~\ref{lem3.1} slightly if necessary to avoid these lines. Since the auxiliary representation is proper, sufficiently small translations preserve all crossings and nonedges. Thus $H$ is unchanged and Lemma~\ref{lem3.1}(i) still guarantees the required order of crossings.
		
		\par Restoring the main paths gives an intersection graph $G$ with $b(G)\leq k$. If $G$ admitted a proper $B_{k+1}$-VPG representation, the paths $\Phi(Q_{i,v})$ in~\eqref{eq1} would satisfy the hypothesis of Lemma~\ref{lem4.1}, yielding a feasible endpoint assignment. This contradiction gives
		\[
		k+2\leq b_p(G)\leq b(G)+2\leq k+2,
		\]
		where the middle inequality follows from Theorem~\ref{thm2.1}.
		
		\par A clique has at most two auxiliary vertices, whose segments must be perpendicular if both are present. A horizontal segment meeting several main paths has its height in their common $y$-projection, and similarly for a vertical segment and the common $x$-projection. By (i) and the choice of forbidden lines, two perpendicular auxiliary segments cannot both meet the same two intersecting main paths. Nor can an auxiliary segment meet three pairwise intersecting main paths. Since the main paths induce a graph of clique number three, $\omega(G)=3$.
		
		\par We use the coloring in (ii) in every block. The supporting line of a horizontal auxiliary segment meets main paths of at most two colors, since its height is not exceptional and blocks in a row are horizontal translates. We give each horizontal auxiliary segment a color from $\{1,2,3\}$ unused by the main paths it meets, and each vertical auxiliary segment color $4$. Parallel auxiliary segments are disjoint, so $\chi(G)\leq4$.
		
		\par Each main path intersects both a long horizontal segment and a long vertical segment, since its projections are intervals longer than the mesh and the grid lines span the block. The vertices corresponding to the long segments induce a complete bipartite graph. In any $3$-coloring the two parts use disjoint sets of colors, so at least one part is monochromatic. No main path can receive that color, leaving only two colors for the three vertices of a triangle induced by main paths, a contradiction.
	\end{proof}
	
	\par In each construction below, the two groups of paths impose incompatible requirements on the choice of an end of the central path $A$. Lemma~\ref{lem4.2} then gives $G_k$.
	
	\par
\begin{figure}
		\centering
		\begin{tikzpicture}[x=.65cm,y=.78cm,font=\small,line join=round]
			\draw[thick] (0,2)--(0,0)--(2,0);
			\draw[thick,dashed] (4,0)--(4,-1);
			\draw[thick] (4,-1)--(4,-2)--(5,-2);
			\draw[thick,dashed] (5,-2)--(8,-2)--(8,0);
			\draw[thick] (8,0)--(8,2)--(7,2);
			\draw[thick,dashed] (7,2)--(6,2)--(6,1);
			\draw[thick] (6,1)--(6,0)--(4,0);
			\draw[line width=.65pt,double=white,double distance=1.85pt] (2,0)--(4,0);
			\foreach \x/\y/\n/\pos in {0/2/p^*/above,2/0/p/below,4/-1/q/left,5/-2/v/below,8/0/w/right,7/2/z/above,6/1/u/left}{
				\fill (\x,\y) circle (1.8pt) node[\pos] {$\n$};}
			\node at (.54,1.05) {$A$};
			\node at (3,.65) {$B$};
			\node at (5,.45) {$C$};
			\node at (3.48,-1.85) {$D$};
			\node at (6.76,-1.53) {$E$};
			\node at (7.48,1.28) {$F$};
			\node at (5.58,1.94) {$J$};
			\node at (4,-3.13) {(a)};
			\begin{scope}[shift={(10.5,0)}]
				\draw[thick,densely dotted] (-1.25,-2.32)--(-1.25,-1.55);
				\draw[thick] (-1.25,-1.55)--(-1.25,0)--(0,0);
				\draw[thick,dashed] (4,0)--(4,-2)--(5,-2);
				\draw[thick] (4,0)--(6,0)--(6,2)--(7,2);
				\draw[line width=.65pt,double=white,double distance=1.85pt] (0,0)--(4,0);
				\draw[thick] (5,-2)--(8,-2)--(8,0)--(9,0);
				\draw[thick,dashed] (7,2)--(10,2)--(10,0)--(9,0);
				\foreach \x/\y/\n/\pos in {0/0/p_+/below,5/-2/q/below,7/2/u/above,9/0/w/below}{
					\fill (\x,\y) circle (1.8pt) node[\pos] {$\n$};}
				\node at (-1.82,-.93) {$A$};
				\node at (2,.67) {$B$};
				\node at (5.21,.46) {$C$};
				\node at (6.81,-1.54) {$D$};
				\node at (8.52,1.5) {$E$};
				\node at (4.5,-3.13) {(b)};
			\end{scope}
		\end{tikzpicture}
		\caption{Paths at one end of $A$ for (a) $k=1$ and (b) $k=2$. In (b) only the part of $A$ near $p_+$ is shown. Double lines indicate the overlap of $B$ and $C$, and dots indicate the common ends of pairs in $\mathcal E$.}
		\label{fig5}
	\end{figure}
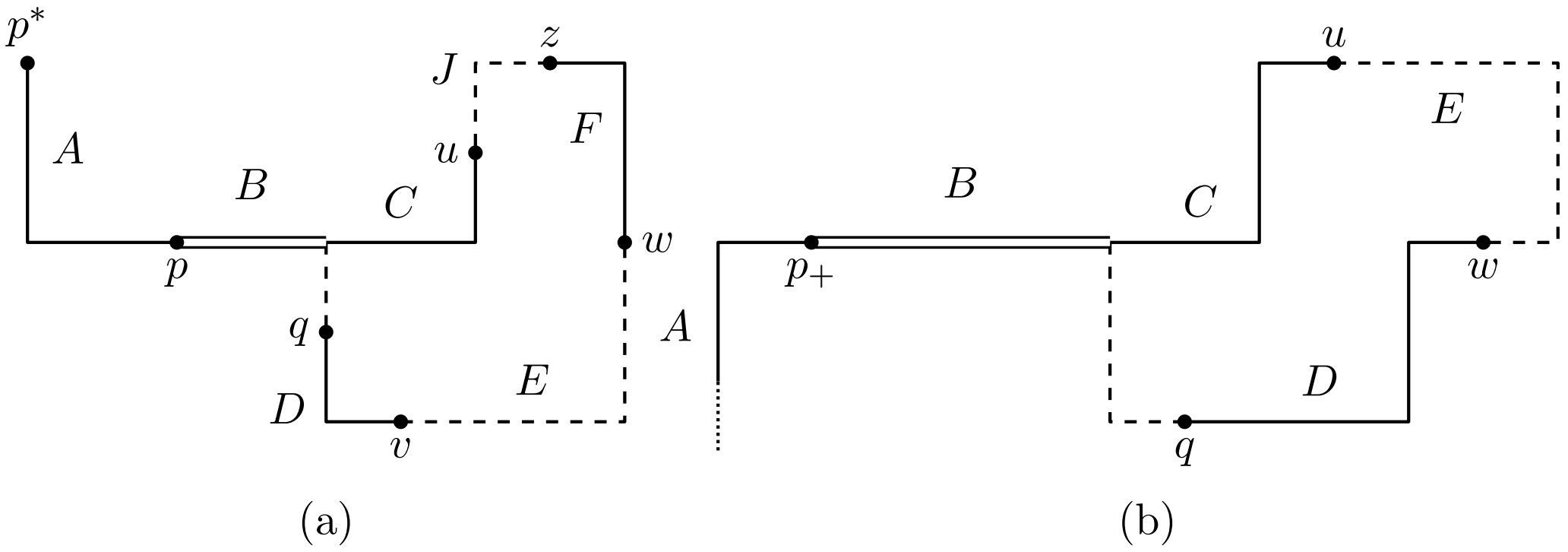

 {\bf Case 1.} $k=2r+1$ for an integer $r\geq0$. A superscript $*$ denotes reflection in the line $y=x$. Set
	\[
	p=(2,0),\quad q=(4,-1),\quad v=(5,-2),\quad w=(8,0),\quad u=(6,1),\quad z=(7,2).
	\]
	The path $A$ runs from $p^*$ through $(0,0)$ to $p$. The arrows below indicate the order of traversal along the other six paths in Fig.~\ref{fig5}(a).
	\[
	\begin{aligned}
		B\colon p\to(4,0)\to q,\quad C\colon p\to (6,0)\to u,\quad D\colon q\to (4,-2)\to v,\\
		E\colon v\to (8,-2)\to w,\quad F\colon w\to (8,2)\to z,\quad J\colon z\to (6,2)\to u.
	\end{aligned}
	\]
	Including the reflections of $B,C,D,E,F,J$ gives thirteen paths in all.
	
	\par On each path, replace the portion extending $1/8$ along each arm of the bend by a staircase of $r+1$ pairs of steps. Each pair consists of a step in the incoming direction followed by one in the outgoing direction, both of length $1/(8(r+1))$. The first and last steps merge with the unchanged portions, leaving $2(r+1)-1=2r+1$ bends. Each path remains monotone in both coordinates, so its projections are unchanged and parallel segments lie on distinct lines. At either end, every segment of the same path perpendicular to the end segment has its supporting line at distance at least $7/8$ from that end. The two end segments are perpendicular, so all three conditions preceding Lemma~\ref{lem4.1} hold.
	
	\par Let $\mathcal E$ consist of the pairs
	\[
	AB,\ AC\ \text{at }p,\quad BD\ \text{at }q,\quad DE\ \text{at }v,\quad
	EF\ \text{at }w,\quad FJ\ \text{at }z,\quad JC\ \text{at }u,
	\]
	together with their reflections in $y=x$. In each pair, the two paths approach their common end from opposite directions. The following lines, in the order of the listed pairs, separate the two paths and meet both only at the common end.
	\[
	x=2,\quad x=2,\quad y=-1,\quad x=5,\quad y=0,\quad x=7,\quad y=1.
	\]
	Thus the common projection of each pair onto the axis perpendicular to the indicated line consists of exactly one point. Since only the portions within $1/8$ of each bend are modified, $B$ and $C$ still overlap on the row $y=0$, their only common height. Among the remaining pairs in this group, only $C$ and $E$ have intersecting projections on both axes. Their only common height is $0$, where $E$ contains just the point $(8,0)$, which does not lie on $C$.
	
	\par Apart from $A$, one group lies in the region $x\geq2$, $y\leq2$ and the other in $x\leq2$, $y\geq2$. Neither contains $(2,2)$, the only point common to these regions. The only triangles are therefore $ABC$ and its reflection, with common projections given by the coordinates of $p$ and $p^*$, respectively.
	
	\par If $p\notin X_A$, feasibility requires $p\in X_B\cap X_C$. The pairs $BD,DE,EF,FJ$ then force the choices $q,v,w,z$ for $D,E,F,J$, respectively, leaving $JC$ uncovered at $u$. Thus $p\in X_A$ and, by reflection, $p^*\in X_A$, contrary to $|X_A|\leq1$.
	
	\par Assign color $1$ to $A,J$, color $2$ to $B,E$, and color $3$ to $C,D,F$, retaining these colors under reflection. This coloring is proper, since the edges are precisely the pairs in $\mathcal E$ together with $BC$ and $B^*C^*$. Between consecutive heights in the list
	\[
	-2,-1,0,1,2,4,5,6,7,8,
	\]
	the sets of colors of the paths intersected by a horizontal line are, in order,
	\[
	\{2,3\},\ \{2\},\ \{1,3\},\ \{1,3\},\ \{2,3\},\ \{3\},\
	\{2,3\},\ \{1,2\},\ \{2,3\}.
	\]
	The first four sets follow from the $y$-projections of $A$ and the first group, and the last five from the $x$-projections of that group before reflection. No path meets a horizontal line outside this range. Thus Lemma~\ref{lem4.2} applies.
	
	\par {\bf Case 2.} $k=2r+2$ for an integer $r\geq0$. Set $p_-=(-1,-4)$ and $p_+=(1,4)$. The path $A$ runs from $p_-$ through $(0,-4)$ and $(0,4)$ to $p_+$. In local coordinates with origin $p_+$, set
	\[
	q=(5,-2),\qquad u=(7,2),\qquad w=(9,0).
	\]
	The other four paths in Fig.~\ref{fig5}(b) are
	\[
	\begin{array}{@{}r@{\colon}c@{\;\to\;}c@{\;\to\;}c@{\;\to\;}l@{\qquad}r@{\colon}c@{\;\to\;}c@{\;\to\;}c@{\;\to\;}l@{}}
		B & (0,0) & (4,0)  & (4,-2) & q, & C & (0,0) & (6,0)  & (6,2)  & u,\\
		D & q     & (8,-2) & (8,0)  & w, & E & u     & (10,2) & (10,0) & w.
	\end{array}
	\]
	Let $\bar B,\bar C,\bar D,\bar E$ be the images of $B,C,D,E$, respectively, under a half-turn about the global origin, with the induced order of traversal.
	
	\par Replacing the first bend of each of the nine paths by the staircase of Case~1 gives $2r+2$ bends per path. The half-turn still exchanges the two groups of four paths. For $r\geq1$, the modified path $A$ is no longer invariant under the half-turn. Each new vertical segment lies within $1/8$ of the original vertical supporting line, which is at distance at least one from either end. The staircase advances toward the second bend without reaching it, so none of its horizontal steps lies on the line of the final segment. Thus parallel segments of each path have distinct supporting lines. The two ends have different $x$-coordinates, so all three conditions preceding Lemma~\ref{lem4.1} hold.
	
	\par Let $\mathcal E$ consist of $AB,AC$ at $p_+$, $BD$ at $q$, $CE$ at $u$, and $DE$ at $w$, together with $A\bar B,A\bar C$ at $p_-$ and $\bar B\bar D,\bar C\bar E,\bar D\bar E$ at the images of $q,u,w$, respectively. In local coordinates the pairs $AB,AC,BD,CE$ have common $x$-projections $\{0\},\{0\},\{5\},\{7\}$, respectively. The only local height common to $D$ and $E$ is $0$, where their respective $x$-coordinates range over $[8,9]$ and $[9,10]$. Thus the two paths in each specified pair meet only at the indicated end and approach it from opposite directions.
	
	\par The staircase replacements preserve all projections. The only additional edge among $A,B,C,D,E$ is $BC$, due to the overlap at local height $0$. The paths $C$ and $D$ are disjoint on this row, the only one meeting both. Apart from $A$, the two groups have disjoint height ranges. Thus the only triangles are $ABC$ and $A\bar B\bar C$, with common projections given by the coordinates of $p_+$ and $p_-$, respectively.
	
	\par If $p_+\notin X_A$, feasibility requires $p_+\in X_B\cap X_C$. The pairs $BD$ and $CE$ then force the choices $q$ for $D$ and $u$ for $E$, leaving $DE$ uncovered at $w$. Thus $p_+\in X_A$. The same argument for the barred paths forces $p_-\in X_A$, contrary to $|X_A|\leq1$.
	
	\par Assign color $1$ to $A,D,\bar D$, color $2$ to $B,\bar B,E,\bar E$, and color $3$ to $C,\bar C$. Paths of the same color are disjoint. In global coordinates, the paths meeting a horizontal line have colors $\{1,2\}$ at heights in $(2,4)$ and $\{2,3\}$ at heights in $(4,6)$. The same color sets occur at the opposite heights, since the $y$-projection of $A$ is $[-4,4]$. At heights in $(-2,2)$ the line meets only $A$. Thus the hypotheses of Lemma~\ref{lem4.2} hold.
	
	\par Together with Theorem~\ref{thm2.1} and Proposition~\ref{prop2.1}, the two cases complete the proof of Theorem~\ref{thm1.1}.
	
	\begin{corollary}\label{cor4.1}
		Fix an integer $k\geq0$. The least integer $t\geq0$ for which $B_k$-VPG $\subseteq PB_t$-VPG is $1$ if $k=0$ and $k+2$ if $k\geq1$. For any integer $t\geq0$, the reverse inclusion $PB_t$-VPG $\subseteq B_k$-VPG holds if and only if $t\leq k$.
	\end{corollary}
	\begin{proof}
		\par The first assertion follows from Theorem~\ref{thm1.1}. The reverse inclusion holds by definition for $t\leq k$. For $t>k$, a counterexample is the graph of bend number $t$ in $PB_t$-VPG constructed by Chaplick et al.~\cite{chaplick2012bend}.
	\end{proof}
	
	\section{Triangle-free graphs}
	
	\par For $k\geq1$, extend the segments of the $C_5$ drawing in Section~2 past the four corners of the rectangle and attach a pair of staircase paths from Chaplick et al.~\cite{chaplick2012bend} to each segment. Lemma~\ref{lem3.1} then gives $T_k$. In a proper $B_k$-VPG representation of $T_k$, the crossings within each pair would force the two selected crossings of each cycle path with its neighbors to lie on the same end segment.
	
	\begin{theorem}\label{thm5.1}
		For each integer $k\geq0$, there is a triangle-free graph $T_k$ with $b(T_k)=k$, $b_p(T_k)=k+1$, and $\chi(T_k)=3$.
	\end{theorem}
	\begin{proof}
		\par For $k=0$ the cycle $C_5$ suffices. Suppose $k\geq1$ and let $z_i=(i,i)$ for $0\leq i\leq k$. For $0\leq i<k$, two paths follow complementary routes around the unit square with opposite corners $z_i$ and $z_{i+1}$. One goes right and then up, the other up and then right. They exchange roles at each successive square, so neither bends at an intermediate $z_i$. Extending their first and last segments by $1/4$ beyond $z_0$ and $z_k$, respectively, gives crossings at $z_0,\ldots,z_k$ with one bend per path between successive crossings (Fig.~\ref{fig6}(a)).
		
		\par We split the top side of a rectangle at its midpoint, retaining the midpoint as a common end, and extend the segments beyond the four corners to form interior crossings. We choose one endpoint per segment, using the outer endpoints of the two top segments.
		
		\par We center disjoint squares at the five chosen endpoints, each small enough to meet only the corresponding segment. Each square contains a scaled copy of the staircase pair with $z_k$ at the chosen endpoint. We rotate or reflect the pair so that one path approaches $z_k$ from the side away from the rectangle and continues along the segment toward the rectangle without an additional bend. This gives a {\em main path}. Its {\em mate} ends just beyond $z_k$. The main paths cross at every intersection except the common end at the midpoint of the top side (Fig.~\ref{fig6}(b)).
		
		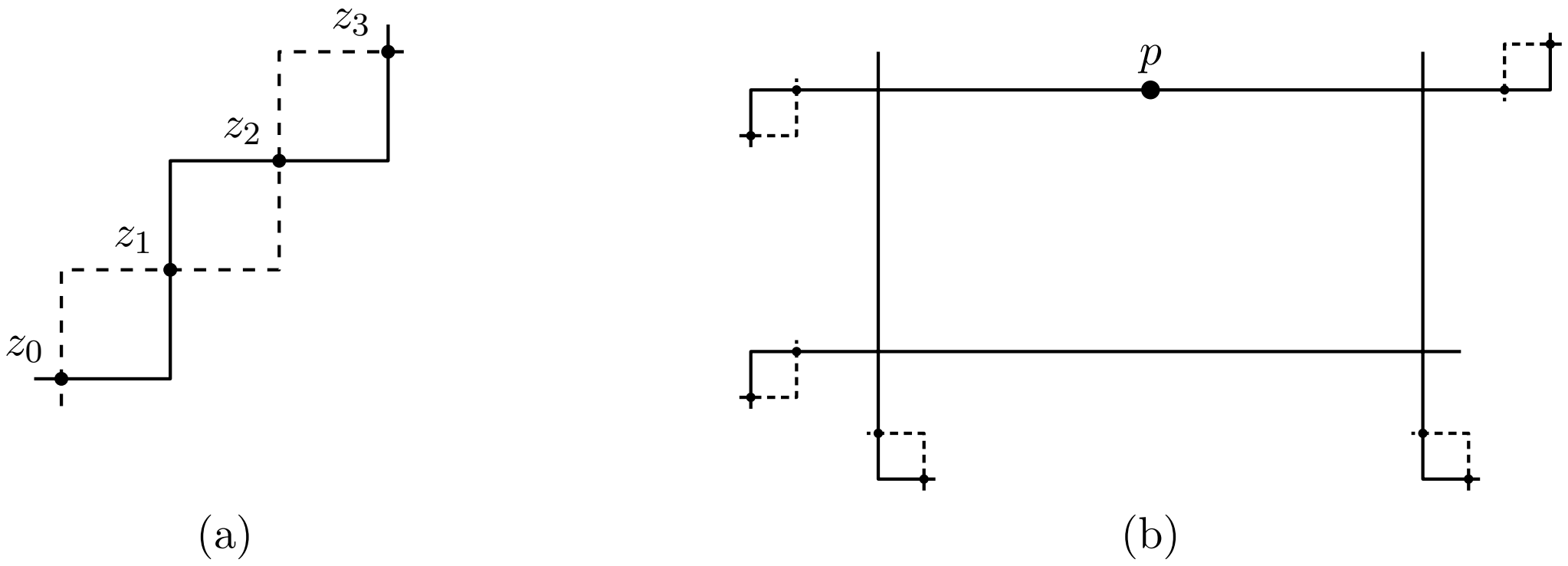
\begin{figure}
			\centering
			\begin{tikzpicture}[x=.94cm,y=.94cm,font=\small,line join=round]
				\draw[thick] (-.25,0)--(1,0)--(1,2)--(3,2)--(3,3.25);
				\draw[thick,dashed] (0,-.25)--(0,1)--(2,1)--(2,3)--(3.25,3);
				\foreach \a in {0,1,2,3}{\fill (\a,\a) circle (1.7pt) node[above left] {$z_\a$};}
				\node at (1.5,-1.45) {(a)};
				\begin{scope}[shift={(7.5,.25)}]
					\draw[thick] (-.75,2.4)--(2.5,2.4)--(5.75,2.4)
					(-.75,0)--(5.35,0) (0,-.75)--(0,2.75) (5,-.75)--(5,2.75);
					\fill (2.5,2.4) circle (2.3pt) node[above] {$p$};
					\foreach \x/\y/\a in {-.75/2.4/0,5.75/2.4/180,-.75/0/0,0/-.75/90,5/-.75/90}{
						\begin{scope}[shift={(\x,\y)},rotate=\a]
							\draw[thick] (-.42,-.525)--(-.42,0)--(0,0);
							\draw[thick,dash pattern=on 2pt off 1.4pt] (-.525,-.42)--(0,-.42)--(0,.105);
							\fill (-.42,-.42) circle (1.15pt) (0,0) circle (1.15pt);
						\end{scope}
					}
					\node at (2.5,-1.7) {(b)};
				\end{scope}
			\end{tikzpicture}
			\caption{(a) Two paths with three bends each. (b) The five main paths and their dashed mates for $k=1$. Small dots mark crossings with mates. The two top paths meet at $p$. The auxiliary segments are omitted.}
			\label{fig6}
		\end{figure}
		
		\par Lemma~\ref{lem3.1} applies to these ten paths, including the two that share an end. Let $T_k$ denote the resulting graph. The ten original vertices induce a $5$-cycle with a leaf attached to each vertex. By Lemma~\ref{lem3.1}(ii), no auxiliary vertex belongs to a triangle, so $T_k$ is triangle-free. The construction gives $b(T_k)\leq k$.
		
		\par Suppose $T_k$ admits a proper $B_k$-VPG representation and choose the crossings given by Lemma~\ref{lem3.1}(i). For a main path and its mate, consider the two subpaths between the chosen crossings corresponding to $z_i$ and $z_{i+1}$. These subpaths have at least two bends in total. Indeed, if they had at most one bend in total, one subpath would be straight, placing the two crossings on the same row or column. A path with exactly one bend cannot join two such points, and two straight segments cannot cross twice.
		
		\par By Lemma~\ref{lem3.1}(i), the $k$ subpaths on each path have disjoint interiors and their endpoints are interior crossings. Thus the pair has at least $2k$ bends between the selected crossings for $z_0$ and $z_k$. Since each path has at most $k$ bends, all $k$ must occur between these crossings on each path.
		
		\par Orient each main path so that the selected crossings with its mate occur in the order corresponding to $z_0,\ldots,z_k$. In the original drawing, each main path meets both neighboring paths on the cycle after passing through $z_k$. By Lemma~\ref{lem3.1}(i), both selected crossings with these neighbors occur after the crossing corresponding to $z_k$, even when the original intersection was a shared end. Hence both lie on the final segment of the main path.
		
		\par The final segments of consecutive main paths must be perpendicular. Their directions would thus alternate between horizontal and vertical around a $5$-cycle, which is impossible. Hence $b_p(T_k)\geq k+1$, and Theorem~\ref{thm2.2} gives $k+1\leq b_p(T_k)\leq b(T_k)+1\leq k+1$.
		
		\par Finally, we color the cycle and its leaves with three colors and assign colors $1$ and $2$ to the horizontal and vertical auxiliary segments, respectively. By the construction in Lemma~\ref{lem3.1}, only a segment $L_e$ can have the same color as a neighbor among the ten original vertices. We recolor each such $L_e$ with color $3$. These segments are pairwise disjoint, and each meets exactly one of the original paths, whose color is either $1$ or $2$. The resulting coloring is proper, and the cycle requires three colors.
	\end{proof}
	
	\section{Conclusion}
	
	\par By Corollaries~\ref{cor3.1} and~\ref{cor4.1}, the optimal uniform bend bound for proper representations of $B_k$-VPG graphs remains unchanged under the additional requirement that all paths of a prescribed $B_k$-VPG drawing be approximated simultaneously to arbitrary accuracy in Hausdorff distance.
	
	\par For triangle-free graphs the maximum gap is one, and the examples in Theorem~\ref{thm5.1} are $3$-colorable. The graphs $G_k$ attain a gap of two with clique number three, but the long grid segments force a fourth color. Can a $3$-colorable VPG graph $G$ satisfy $b_p(G)=b(G)+2$?
	
	\vspace{6mm}
	\noindent\textbf{Acknowledgements} This work was funded in part by the National Natural Science Foundation of China (Grant No. 12671410).
	
	\vspace{2mm}
	\noindent\textbf{Data Availability} All constructions and proofs are given in the article.
	
	\vspace{2mm}
	\noindent\textbf{Conflict of interest} The authors have no relevant financial or non-financial interests to disclose.

\end{document}